\documentclass[11pt,reqno]{amsart}
\usepackage[T1]{fontenc}
\usepackage{lmodern}
\usepackage{amsmath,amssymb,amsthm}
\usepackage[a4paper,textwidth=6.49in,textheight=9.77in,centering]{geometry}
\usepackage[
 hyperfootnotes=false,colorlinks,linkcolor={blue},citecolor={magenta},
 filecolor={blue},urlcolor={blue},plainpages=false,pdfpagelabels
]{hyperref}
\hypersetup{pdftitle={A positive proportion of primes are ordinary for Ramanujan's discriminant},pdfauthor={Haowu Wang, Shaoyun Yi, Bohan Zhang}}
\newtheorem{theorem}{Theorem}[section]
\newtheorem{lemma}[theorem]{Lemma}
\newtheorem{proposition}[theorem]{Proposition}
\theoremstyle{remark}
\newtheorem{remark}[theorem]{Remark}
\numberwithin{equation}{section}
\allowdisplaybreaks[1]
\makeatletter
\@namedef{subjclassname@2020}{
  \textup{2020} Mathematics Subject Classification}
\makeatother
\AtBeginDocument{\abovedisplayskip=7pt plus2pt minus2pt
                 \belowdisplayskip=7pt plus2pt minus2pt}

\begin{document}
\title[Ordinary primes for Ramanujan's discriminant]{A positive proportion of primes are ordinary for Ramanujan's discriminant}
\author{Haowu Wang}
\author{Shaoyun Yi}
\address[Shaoyun Yi]{School of Mathematical Sciences, Xiamen University, Xiamen, Fujian 361005, China}
\email{yishaoyun926@xmu.edu.cn}
\author{Bohan Zhang}
\address[Haowu Wang and Bohan Zhang]{School of Mathematics and Statistics, Wuhan University, Wuhan 430072, Hubei, China}
\email{haowu.wangmath@whu.edu.cn, bhzhang.math@whu.edu.cn}
\date{\today}

\begin{abstract}
Let \(\tau\) be the Ramanujan tau function. We show that the primes \(p\) for which \(p\nmid\tau(p)\), namely the ordinary primes for Ramanujan's discriminant \(\Delta\), have lower relative natural density greater than \(1/500\). This settles the infinitude question for \(\Delta\). To prove the result, we identify the powers of ordinary primes in the common denominators of \(\tau(n)/n\) and prove the exponential growth of these denominators using a determinant of Fourier coefficients.
\end{abstract}
\maketitle

\section{Introduction and main results}
Ramanujan's 1916 work on divisor sums led him to conjectures on the multiplicative properties and size of the coefficients \(\tau(n)\) of the level-one cusp form of weight twelve \cite[\S\S16--18]{Ram16}
\begin{equation}\label{delta-product}
 \Delta(q)=q\prod_{n\ge1}(1-q^n)^{24}=\sum_{n\ge1}\tau(n)q^n,
 \qquad q=e^{2\pi\mathrm{i}z},\quad\operatorname{Im}z>0.
\end{equation}
A prime \(p\) is called ordinary for \(\Delta\) if \(p\nmid\tau(p)\).
Ordinarity at a fixed prime underlies Hida's families of modular forms \cite{Hid86}.
For a fixed non-CM newform of weight two or three, Gee \cite[Lemma~3.2]{Gee09} proved that each prime in a density-one set has an ordinary place above it in the coefficient field.

For \(\Delta\), Gouv\^ea's model \cite[\S3]{Gou97} predicts only \(O(\log\log x)\) nonordinary primes up to \(x\).
Lygeros and Rozier \cite[\S8]{LR10} found that the nonordinary primes below \(10^{10}\) are precisely
\[
  2,\qquad 3,\qquad 5,\qquad 7,\qquad 2411,\qquad 7\,758\,337\,633 .
\]
Laptyeva and Murty \cite[\S2]{LM14} asked whether nonordinary primes have density zero.
Boxer, Calegari, Gee, Newton, and Thorne \cite[\S1.1]{BCG+25} noted that even the infinitude of ordinary primes was open.

We reduce the ordinary-prime problem for Ramanujan's discriminant to a denominator estimate. Our main theorem shows that the ordinary primes have positive lower relative natural density and are therefore infinite in number.

\begin{theorem}\label{thm}
If \(\pi_{\rm ord}(x)\) counts the ordinary primes among the \(\pi(x)\) primes up to \(x\), then
\[
  \liminf_{x\to\infty}\frac{\pi_{\rm ord}(x)}{\pi(x)}>\frac1{500}.
\]
\end{theorem}
Calegari, Dimitrov, and Tang \cite[\S15.5]{CDT24} related the infinitude question to the denominators of the Eichler integral with coefficients \(\tau(n)/n^{11}\). We show that the powers of ordinary primes can be read off exactly from \(\tau(n)/n\). 
Write \(v_p(n)\) for the exponent of \(p\) in a positive integer \(n\).
We use natural logarithms and write \(\log_p N=\log N/\log p\).
For an integer \(N\ge1\) and a prime \(p\le N\), 
\begin{equation}\label{lcm-valuation}
 \lfloor\log_p N\rfloor
 =\max_{1\le n\le N}v_p(n)
 =v_p\!\bigl(\operatorname{lcm}(1,\ldots,N)\bigr).
\end{equation}
\begin{proposition}\label{den}
For an integer \(N\ge1\), let \(d_N\) be the least common multiple of the denominators of \(\tau(n)/n\) in lowest terms for \(1\le n\le N\).
Then
\begin{equation}\label{e_defn_dN}
 d_N=\prod_{\substack{p\le N\\p\nmid\tau(p)}}p^{\lfloor\log_pN\rfloor},
 \qquad \frac{\log d_N}{N}-\frac{\pi_{\rm ord}(N)}{\pi(N)}\longrightarrow0\quad(N\to\infty).
\end{equation}
\end{proposition}

Note that \(2\nmid d_N\), since \(\tau(2)=-24\).
For each prime \(p\le N\), put \(a_p=\lfloor\log_p N\rfloor\).
If \(p\) is ordinary, \eqref{hecke-mod-p} gives \(p\nmid\tau(p^{a_p})\). Thus, the denominator of
\(\tau(p^{a_p})/p^{a_p}\) in lowest terms is \(p^{a_p}\).
This realizes the full power of \(p\) in \(d_N\) at an odd index \(p^{a_p}\le N\).
Therefore, the odd indices suffice to recover \(d_N\). This motivates us to define
\begin{equation}\label{e_defn_Gr}
 G_r(q)=\sum_{\substack{n\ge1\\ n\equiv r\bmod4}}\frac{\tau(n)}{n}\,q^n
 \qquad(r=1,3).
\end{equation}

The division by \(n\) exposes the primes in Proposition~\ref{den}, and \(q\,d/dq\) recovers the corresponding terms of \(\Delta\).
The rotation \(q\mapsto\mathrm iq\) acts by \(\mathrm i\) and \(-\mathrm i\) on the two odd residue classes, respectively.

To bound \(d_N\) from below, we compare the \(2\)-adic valuation and the complex absolute value of a nonzero determinant of low Fourier coefficients. This comparison is analogous to the use of local estimates on spaces filtered by order of vanishing in \cite[\S\S7.3--7.4]{CDT24}. 
Let \(\theta_3,\theta_4\) be the third and fourth Jacobi theta constants \cite[(20.2.3)--(20.2.4)]{DLMF}, and put
\[
 \begin{gathered}
 \theta_3(q)=\sum_{n\in\mathbb Z}q^{n^2},\qquad
 \theta_4(q)=\theta_3(-q),\\[2pt]
 t=\frac14\!\left(\frac{\theta_3(q)}{\theta_4(q)}-1\right),\qquad
 A=\theta_3(q^2)^2,\qquad X=\frac{q A'(q)}{A(q)^3}.
 \end{gathered}
\]
For each integer \(H\ge1\), we introduce the matrix
\begin{equation}\label{cols}
 \left([q^n]\;t^aX^b
 \left(\frac{G_1}{A^{10}}\right)^\ell
 \left(\frac{G_3}{A^{10}}\right)^h\right)_{n,\, (a,b,\ell,h)},
 \qquad
 \begin{gathered}
 n, a,b,\ell,h\in\mathbb Z_{\ge0},\quad a<H,\\
 b+10(\ell+h)<50.
 \end{gathered}
\end{equation}
Here, \([q^n]\) extracts the coefficient of \(q^n\).
We write \(\eta=(b,\ell,h)\) for an admissible triple, \(j=\ell+h\) for its total degree in \(G_1,G_3\), and \(V_\eta=X^b(G_1/A^{10})^\ell(G_3/A^{10})^h\). For each admissible \(\eta\), the columns are obtained from \(V_\eta,tV_\eta,\ldots,t^{H-1}V_\eta\). A rational linear combination of the columns therefore corresponds to a series \(\sum_\eta P_\eta(t)V_\eta\), where \(P_\eta\in\mathbb Q[t]\) and \(\deg P_\eta<H\).

The weight \(10\) in \eqref{cols} comes from the factor \(A^{10}\) in \(dG_r/dt\); see Proposition~\ref{prop:theta}. By Proposition~\ref{prop:v2-Gr}, each \(G_r/A^{10}\) has a \(2\)-adic expansion of \(X\)-degree at most \(10\), so the column expansion has degree at most \(b+10j\) in \(X\). Since \(b\ge0\), the condition \(b+10j<50\) in \eqref{cols} gives \(0\le j\le4\). For fixed \(a\) and \(j\), there are \((j+1)(50-10j)\) columns. The number of columns and the sum of their degrees in \(G_1,G_3\) are, respectively,
\[
 H\sum_{j=0}^4 (j+1)(50-10j)=350H,\qquad
 H\sum_{j=0}^4 j(j+1)(50-10j)=700H.
\]

When \(H=1\), every column has \(a=0\). Since \(A\) and \(X\) are even in \(q\) while \(G_1\) and \(G_3\) are odd, the entries in a column of degree \(j\) vanish at indices \(n\not\equiv j\pmod2\). Among the rows \(0\le n<350\), the \(175\) rows with odd \(n\) can have nonzero entries only in the \(80+80=160\) columns with \(j=1,3\). These \(175\) rows are linearly dependent, so the square submatrix formed by the first \(350\) rows is singular. 

For each \(H\ge1\), we consider the rows in order of increasing \(n\), retaining row \(n\) precisely when it lies outside the \(\mathbb Q\)-span of the preceding rows. For each column we have
\begin{equation}\label{eq:integral}
 d_N^j t^aV_\eta
 =t^aX^bA^{-10j}(d_NG_1)^\ell(d_NG_3)^h.
\end{equation}
The right-hand side has integral Fourier coefficients through degree \(N\). Indeed, \(t,X,A^{-1}\in\mathbb Z[[q]]\) by \eqref{e_t_defn} and the discussion following it, and \([q^n](d_NG_r)\in\mathbb Z\) for \(0\le n\le N\) by \eqref{e_defn_Gr} and the definition of \(d_N\) as in \eqref{e_defn_dN}.
The main properties of the matrix \eqref{cols} are summarized below.

\begin{lemma}\label{minor}
The matrix in \eqref{cols} has full column rank \(350H\).
The retained degrees \(k_0<\dots<k_{350H-1}\) satisfy \(i\le k_i\le i+C\) for some integer \(C\) independent of \(H\).
Let \(T_H\) be the determinant of the retained rows in any fixed column order.
Then, for every integer \(N\ge350H+C\),
\[
 d_N^{700H}T_H\in\mathbb Z\setminus\{0\}.
\]
\end{lemma}

Extend \(v_p\) to nonzero rational numbers by \(v_p(m/n)=v_p(|m|)-v_p(|n|)\), and set \(v_p(0)=+\infty\).
As \(d_N\) is odd, the nonzero integer \(d_N^{700H}T_H\) has \(2\)-adic valuation \(v_2(T_H)\) and thus
\begin{equation}\label{gap}
 700H\log d_N\ \ge\ v_2(T_H)\log2-\log|T_H|
 \qquad(N\ge350H+C).
\end{equation}
For \(N=350H+O(1)\), a lower bound of order \(H^2\) on the right forces \(\log d_N\) to grow linearly.
We therefore bound \(v_2(T_H)\) from below and \(|T_H|\) from above.
\begin{lemma}\label{bounds}
The determinants \(T_H\) of Lemma~\ref{minor} satisfy
\[
 \liminf_{H\to\infty}\frac{v_2(T_H)\log2-\log|T_H|}{350H^2}>\frac75 .
\]
\end{lemma}

\begin{proof}[Proof of Theorem~\ref{thm}]
For every sufficiently large integer \(N\), take \(H=\lfloor(N-C)/350\rfloor\).
Then \(350H+C\le N<350(H+1)+C\), so \eqref{gap} applies and \(350H/N\to1\).
It follows that
\[
 \frac{\log d_N}{N}\ge
 \frac{350H}{N}\,\frac1{700}\,
 \frac{v_2(T_H)\log2-\log|T_H|}{350H^2}.
\]
By Lemma~\ref{bounds}, the lower limit exceeds \((7/5)/700=1/500\).
Proposition~\ref{den} gives the same lower limit for \(\pi_{\rm ord}(N)/\pi(N)\), and both counting functions are constant between consecutive integers.
\end{proof}

Proposition~\ref{den} and Lemmas~\ref{minor} and \ref{bounds} are proved in Sections~\ref{sec:denominators}, \ref{sec:series} and \ref{sec:bounds}, respectively.

\section{Recovering ordinary primes from denominators}\label{sec:denominators}
For any prime \(p\) and positive integer \(m\) with \(p\nmid m\), multiplicativity and the Hecke relation give
\begin{equation}\label{e_Hecke_relation}
  \tau(p^a m)=\tau(p^a)\tau(m),\qquad
 \tau(p^{a+1})=\tau(p)\tau(p^a)-p^{11}\tau(p^{a-1})\quad(a\ge1).
\end{equation}
If \(p\mid\tau(p)\), induction from \(a=0,1\) and \eqref{e_Hecke_relation} give
\begin{equation}\label{hecke-divisibility}
 p^a\mid\tau(p^a)\qquad(a\ge0).
\end{equation}
If \(p\nmid\tau(p)\), reducing the Hecke relation \eqref{e_Hecke_relation} modulo \(p\) instead gives
\begin{equation}\label{hecke-mod-p}
 \tau(p^a)\equiv\tau(p)^a\not\equiv0\pmod p\qquad(a\ge0).
\end{equation}

\begin{proof}[Proof of Proposition~\ref{den}]
Fix \(p\le N\) and put \(a_p=\lfloor\log_pN\rfloor\).
For \(n=p^a m\le N\) with \(p\nmid m\), the denominator of \(\tau(n)/n\) in lowest terms has \(p\)-part at most \(p^a\le p^{a_p}\).
If \(p\mid\tau(p)\), multiplicativity and \eqref{hecke-divisibility} give
\[
 \frac{\tau(n)}{n}=\frac{\tau(p^a)}{p^a}\frac{\tau(m)}{m}\in\frac1m\mathbb Z.
\]
Its denominator is therefore prime to \(p\).
If \(p\nmid\tau(p)\), then by \eqref{hecke-mod-p} the fraction at \(n=p^{a_p}\) has denominator \(p^{a_p}\).
This proves the product formula for \(d_N\) in \eqref{e_defn_dN}.
Taking logarithms and using \eqref{lcm-valuation}, we obtain
\[
 \log\operatorname{lcm}(1,\ldots,N)=\sum_{p\le N}a_p\log p,
 \qquad \log d_N=\sum_{\substack{p\le N\\p\nmid\tau(p)}}a_p\log p.
\]
All terms \(\log N-a_p\log p\) are nonnegative, so
\begin{align*}
 0\le \pi_{\rm ord}(N)\log N-\log d_N
 &=\sum_{\substack{p\le N\\p\nmid\tau(p)}}(\log N-a_p\log p)\\
 &\le \sum_{p\le N}(\log N-a_p\log p)
   =\pi(N)\log N-\log\operatorname{lcm}(1,\ldots,N).
\end{align*}
Only \(p\le\sqrt N\) have \(a_p\ge2\), and \((a_p-1)\log p\le\log N\). Hence
\[
 0\le \log\operatorname{lcm}(1,\ldots,N)-\sum_{p\le N}\log p
   =\sum_{p\le\sqrt N}(a_p-1)\log p\le\sqrt N\log N.
\]
By the prime number theorem, \(\pi(N)\log N\sim N\) and \(\sum_{p\le N}\log p\sim N\). Thus \(\pi_{\rm ord}(N)\log N-\log d_N=o(N)\). Dividing by \(N\) and using \(\pi_{\rm ord}(N)\le\pi(N)\) gives the desired limit.
\end{proof}

\section{The rank of the Fourier coefficient matrix}\label{sec:series}
We prove Lemma~\ref{minor} by showing that the \(350\) functions \(V_\eta\) are independent over \(\mathbb Q(t)\) and then applying Shidlovsky's estimate \cite[Theorem~3.2.8]{CDT24} to their polynomial combinations.
The \(G_r\) are holomorphic on \(|q|<1\) by convergence of the series for \(\Delta\).
Jacobi's products show that \(\theta_4\) and \(A\) have no zeros there \cite[(20.5.3)--(20.5.4)]{DLMF}, so all the columns in \eqref{cols} are holomorphic.
Only odd squares survive in \(\theta_3-\theta_4\), which gives
\begin{equation}\label{e_t_defn}
 t=\frac{\theta_3-\theta_4}{4\theta_4}
   =\frac{1}{\theta_4}\sum_{m\ge0}q^{(2m+1)^2}
   \in q+q^2\mathbb Z[[q]].
\end{equation}
Both \(\theta_4\) and \(A\) have integral coefficients and constant term one, so their inverses and \(X=qA'(A^{-1})^3\) also have integral coefficients. Put
\begin{equation}\label{e_s_defn}
 s=\frac{\theta_3^2-\theta_4^2}{\theta_3^2+\theta_4^2},\qquad
 w=\frac{s(\mathrm iq)}{\mathrm i},\qquad
 \partial=\frac{q}{A^2}\frac{d}{dq}.
\end{equation}
Since \(t=q+O(q^2)\) and \(s=4q+O(q^2)\), either \(t\) or \(s\) can serve as a local parameter at \(q=0\).
In particular, we can differentiate the series with respect to either variable by the chain rule.

\begin{proposition}\label{prop:theta}
The parameters \(s\), \(w\), and the operator \(\partial\) satisfy
\begin{equation}\label{pull}
 s=\frac{4t+8t^2}{1+4t+8t^2},\qquad
 w=\frac{4t+8t^2}{1+4t}=\frac{s}{\sqrt{1-s^2}},\qquad
 A(\mathrm iq)^2=(1-s^2)A^2,
\end{equation}
where \(\sqrt{1-s^2}\) denotes the branch with value \(1\) at \(s=0\).
Moreover,
\begin{equation}\label{period}
 \partial=s(1-s^2)\frac{d}{ds}=w\frac{d}{dw},\qquad
 \partial A=AX,\qquad \partial(AX)=s^2(1-s^2)A,
\end{equation}
and
\begin{equation}\label{oddpart}
 \frac{4}{A^{10}}\partial(G_1+G_3)\in s\,\mathbb Z[s^2],\qquad
 \frac{4}{A^{10}}\partial(G_1-G_3)\in w\,\mathbb Z[s^2].
\end{equation}
In particular, \(A^{-10}\,dG_r/dt\in\mathbb Q(t)\) for \(r=1,3\).
\end{proposition}

\begin{proof}
The duplication formula \cite[(20.7.14)]{DLMF} gives \(\theta_3^2=A+\theta_2(q^2)^2\), where \(\theta_2\) is the second Jacobi theta constant.
Since \(\theta_2(q^2)^2=4q(\sum_{n\ge0}q^{2n(n+1)})^2\) is odd in \(q\), substituting \(q\) for \(-q\) yields \(\theta_4^2=A-\theta_2(q^2)^2\).
Thus, 
\[\theta_3^2=A(1+s),\qquad \theta_4^2=A(1-s).\]
The substitution \(q\mapsto\mathrm iq\) fixes \(\theta_3+\theta_4\) and sends \(\theta_3-\theta_4\) to \(\mathrm i(\theta_3-\theta_4)\), as seen from the parity of the relevant squares. 
Consequently,
\[
 A(\mathrm iq)=\theta_3\theta_4,\qquad
 w=\frac{\theta_3^2-\theta_4^2}{2\theta_3\theta_4}.
\]
The substitution \(\theta_3/\theta_4=1+4t\) then establishes \eqref{pull}.

The duplication formula identifies \(s=\theta_2(q^2)^2/\theta_3(q^2)^2\) as the elliptic modulus corresponding to \(q^2\).
The derivative formula in \cite[Ch.~17, Entry~9(i)]{Ber91} and the hypergeometric expression for the elliptic integral \cite[(19.5.1), (22.2.2)]{DLMF} give
\[
 q\frac{ds}{dq}=s(1-s^2)A^2,\qquad
 A={}_2F_1\!\left(\tfrac12,\tfrac12;1;s^2\right).
\]
The first identity and \eqref{pull} yield the two expressions for \(\partial\).
By definition, \(\partial A=AX\). The Gauss equation \cite[(15.10.1)]{DLMF} for \(A\) reads \(\frac{d}{ds}(s(1-s^2)\frac{dA}{ds})=sA\). This proves \eqref{period}.

Jacobi's products \cite[\S20.5(i)]{DLMF} give \(\theta_2\theta_3\theta_4^4=2q^{1/4}\prod_{n\ge1}(1-q^n)^6\).
Raising to the fourth power and using \(\theta_2^4=\theta_3^4-\theta_4^4\) (see \cite[(20.7.1)]{DLMF}) yields
\[
 16\Delta=(\theta_3^4-\theta_4^4)\theta_3^4\theta_4^{16},
 \qquad
 \frac{4\Delta}{A^{12}}=s(1-s^2)^2(1-s)^6 .
\]
We observe that \(q\,d(G_1+G_3)/dq\) is the odd part of \(\Delta\).
Since \(s\) is odd and \(A\) is even in \(q\), taking the odd part gives
\[
 \frac{4}{A^{10}}\partial(G_1+G_3)
   =s(1-s^2)^2(1+15s^2+15s^4+s^6)\in s\mathbb Z[s^2].
\]
To obtain \(4A^{-10}\partial(G_1-G_3)\), use \((G_1+G_3)(\mathrm iq)/\mathrm i=G_1-G_3\), replace \(s\) with \(\mathrm iw\) on the right, and multiply by
\((1-s^2)^6/\mathrm i\) using \eqref{pull}. This gives
\[
\frac4{A^{10}}\partial(G_1-G_3)
=w(1-s^2)(1-2s^2)\bigl(1-16s^2(1-s^2)\bigr)
\in w\,\mathbb Z[s^2].
\]
Finally, logarithmically differentiating \((1+4t)^2=(1+s)/(1-s)\) gives \(4\partial t=(1+4t)s\). Since \(s, w\in \mathbb{Q}(t)\) and \(d/dt=(\partial t)^{-1}\partial\), the division by \(\partial t\) gives the desired assertion for \(dG_r/dt\).
\end{proof}

\begin{proof}[Proof of Lemma~\ref{minor}]
In a \(\mathbb Q(t)\)-linear combination of the \(V_\eta\), the coefficient of \(G_1^\ell G_3^h\) is \(A^{-10(\ell+h)}\) times a polynomial in \(X\) over \(\mathbb Q(t)\).
Since \(t\), \(A^{-1}\), \(X\) belong to \(K=\operatorname{Frac}(\mathbb Z[[q]])\), it suffices for the linear independence of \(V_\eta\) to show that \(X\) is transcendental over \(\mathbb Q(t)\) and that \(G_1\), \(G_3\) are algebraically independent over \(K\).

We first prove the transcendence of $X$ over \(\mathbb C(t)\).
The hypergeometric series for \(A\) satisfies
\[
 0<A(s)=\sum_{n\ge0}\left(\frac{\binom{2n}{n}}{4^n}\right)^2s^{2n}
 \leq \sum_{n\ge0}\frac{\binom{2n}{n}}{4^n} s^{2n}=(1-s^2)^{-1/2}, \quad \text{for \(0<s<1\)}.
\]
By \eqref{period}, \(d(AX)/ds=sA\) and \((AX)(0)=0\), so \((AX)(s)=\int_0^s uA(u)\,du\) tends to a finite constant \(c>0\) as \(s\to1^-\). Note that
\[
\frac{dA}{ds}=\frac{AX}{s(1-s^2)} \quad \text{and} \quad \frac{dA/ds}{\,d[\log(1/(1-s^2))]/ds\,}
=\frac{(AX)(s)}{2s^2}\longrightarrow\frac c2, \quad s\to1^-. 
\]
Then integration gives
\[
 A(s)\sim\frac c2\log\frac1{1-s^2} \quad \text{and} \quad
 X(s)=\frac{(AX)(s)}{A(s)}\sim\frac{2}{\log(1/(1-s^2))}, \quad s\to1^-.
\]
In a polynomial relation \(\sum_b p_b(s)X^b=0\), choose a nonzero \(p_b\) with the least vanishing order at \(s=1\), taking the smallest \(b\) in case of equality.
Dividing by this term and letting \(s\to1^-\) gives a contradiction, since every positive power of \(1-s\) tends to zero faster than any inverse power of the logarithm.
Thus \(X\) is transcendental over \(\mathbb C(s)\), hence also over its algebraic extension \(\mathbb C(t)\).

We now prove the algebraic independence of \(G_1\) and \(G_3\) over \(K\). Note that \(K\) is stable under \(\partial\).
Since \(qG_r'\in\mathbb Z[[q]]\) and \(A^{-1}\in K\), we have
\[
 \partial G_r=A^{-2}qG_r'\in K,
\]
where \(G_r'=dG_r/dq\).
Suppose a nonzero polynomial \(P(Y_1,Y_3)\) over \(K\) satisfies \(P(G_1,G_3)=0\).
Order monomials first by total degree and then lexicographically.
Choose such a \(P\) with the least possible leading monomial and normalize its leading coefficient to one.
Extend \(\partial\) to the polynomial ring by \(\partial Y_r=\partial G_r\in K\).
Then \(\partial P\) also vanishes at \((G_1,G_3)\) and has smaller leading monomial if nonzero, so \(\partial P=0\) as a polynomial. Since \(\partial\) commutes with each partial derivative \(P\mapsto P_{Y_r}\), the series \(P_{Y_r}(G_1,G_3)\) is killed by \(\partial\).
It is therefore a constant in \(\mathbb Q\), the constant field of \(\mathbb Q((q))\).
Subtracting this constant from \(P_{Y_r}\) gives a relation of smaller degree, so \(P_{Y_r}\) itself is constant.
Thus \(P\) is linear and some nonzero rational linear combination of \(G_1,G_3\) belongs to \(K\).
Clearing denominators would give
\begin{equation}\label{eq:g=f}
g(aG_1+bG_3)=f,\qquad f,g\in\mathbb Z[[q]],\quad g\ne0,
\end{equation}
where \(a,b\) are coprime integers.
Let \(\nu\) denote the minimal \(11\)-adic valuation among all Fourier coefficients of \(g\) and choose \([q^m]g\) such that
\[v_{11}([q^m]g)=\nu.\]
Take \(L=11^k>m\), with \(k\) even if \(11\nmid a\) and odd otherwise; in the latter case, \(11\nmid b\). 
Since \(L\equiv(-1)^k\bmod4\), the multiplier of \(\tau(L)/L\) in \(aG_1+bG_3\) is prime to \(11\). In addition, \(\tau(11)\equiv1\bmod11\), so \(11\nmid\tau(L)\) by \eqref{hecke-mod-p}. Let us compare the coefficients of \(q^{L+m}\) for \eqref{eq:g=f}. 
The term with Fourier index \(L\) in \(aG_1+bG_3\) contributes a summand of valuation \(\nu-k\) for \(f\).
Every other Fourier index \(n\) in \(aG_1+bG_3\) satisfies \(1\le n\le L+m<2L\) and \(v_{11}(n)\le k-1\), so the associated summand has valuation at least \(\nu-k+1\).
It follows that \(v_{11}([q^{L+m}]f)=\nu-k<0\) for \(k>\nu\), contradicting \(f\in\mathbb Z[[q]]\). This proves the required independence.

To apply the zero estimate, multiply the \(V_\eta\) by the common factor \(A^{49}\).
The resulting functions
\[
 A^{49}V_\eta=A^{49-b-10j}(AX)^bG_1^\ell G_3^h
 \qquad(j=\ell+h)
\]
are exactly the monomials of weighted degree \(49\) in \(A,AX,G_1,G_3\), with weights \(1,1,10,10\), respectively.
By \eqref{period} and \eqref{oddpart}, \(\partial\) exchanges \(A\) and \(AX\) up to rational factors in \(t\), and sends each \(G_r\) to a rational multiple of \(A^{10}\) over \(\mathbb Q(t)\).
Thus, the \(\mathbb Q(t)\)-span of these monomials is stable under \(\partial\), and also under \(d/dt=(\partial t)^{-1}\partial\).

Shidlovsky's estimate \cite[Theorem~3.2.8]{CDT24} now gives a constant \(C_0\), independent of \(H\), such that
\[
 \operatorname{ord}_{t=0}\!\left(\sum_\eta P_\eta(t)A^{49}V_\eta\right)
 \le 350H+C_0
 \qquad\bigl(P_\eta\in\mathbb Q[t],\ \deg P_\eta<H,\ \text{not all zero}\bigr).
\]
Multiplication by \(A^{49}=1+O(q)\) and the change of parameter \(t=q+O(q^2)\) preserve the order of vanishing.
Hence the rows of \eqref{cols} through degree \(350H+C_0\) have full rank \(350H\), since otherwise a nonzero column combination would vanish to higher order.
Consequently, at most \(C_0+1\) rows are skipped before the last retained row, so \(i\le k_i\le i+C\), where \(C=\lceil C_0 \rceil+1\). 
For \(N\ge350H+C\), multiplying each column \(t^aV_\eta\) by \(d_N^j\) clears the denominators through every retained degree; see \eqref{eq:integral}.
The sum of the column degrees is \(700H\), so the scaled determinant is \(d_N^{700H}T_H\in\mathbb Z\setminus\{0\}\).
\end{proof}

\section{Comparing divisibility and absolute value}\label{sec:bounds}
We prove Lemma~\ref{bounds} by expanding the columns in \(t\) and \(X\) to bound \(v_2(T_H)\), and by estimating the same determinant on circles in \(|q|<1\) to bound \(|T_H|\).

\begin{proposition}\label{prop:v2-Gr}
For \(r=1,3\), there are series \(C_{r,e}(t)\in\mathbb Q[[t]]\) such that
\begin{equation}\label{G-expansion-at-two}
 \frac{8G_r}{A^{10}}=\sum_{e=0}^{10}C_{r,e}(t)X^e,\qquad
 v_2\bigl([t^d]C_{r,e}(t)\bigr)\ge\frac{3d}{2}\quad \text{for any} \; d\ge0.
\end{equation}
\end{proposition}

\begin{proof}
By \eqref{oddpart}, both \(4(G_1+G_3)\) and \(4(G_1-G_3)\) satisfy an equation of the form
\[
 \partial F=u f(s^2)A^{10},\qquad F(0)=0,
\]
with \(f(s^2)\in\mathbb Z[s^2]\) and \(u=s\) and \(u=w\), respectively. 
The initial condition uniquely determines the solution, since the kernel of \(\partial=qA^{-2}d/dq\) consists of constants. Let \(\mathbb Z_{(2)}\) denote the rationals with odd denominator. For each given $f$, we construct a (unique) solution of the form
\begin{equation}\label{F-expansion-at-two}
 F=u\sum_{e=0}^{10}f_e(s^2)A^{10-e}(AX)^e,
 \qquad f_e(s^2)\in\mathbb Z_{(2)}[[s^2]].
\end{equation}
The factor \(u\) gives the required zero constant term. 

To construct the \(f_e\), treat \(A\) and \(AX\) as formal variables with derivatives given by \eqref{period}.
Since \(\partial A=AX\) and \(\partial(AX)=s^2(1-s^2)A\), differentiation preserves total degree \(10\) in these two variables.
We may therefore divide the equation by \(u\) and match the coefficients of the eleven formal monomials with those of \(f(s^2)A^{10}\). For \(u=s\) or \(w\), the quotient \(\partial u/u\) is \(1-s^2\) or \(1\), respectively. We have
\[
[X^e]\frac{\partial F}{uA^{10}}
=
\partial f_e+\frac{\partial u}{u}f_e
 +(11-e)f_{e-1}
 +(e+1)s^2(1-s^2)f_{e+1},
\]
where \(f_{-1}=f_{11}=0\). For \(e=0\), the right hand side is \(f(s^2)\); for \(e\neq 0\), it is zero. We compute
\[
\begin{aligned}
\frac1u\partial\bigl(u s^{2n}A^{10-e}(AX)^e\bigr)
={}&s^{2n}\left(\frac{\partial u}{u}+2n(1-s^2)\right)
       A^{10-e}(AX)^e\\
&+(10-e)s^{2n} A^{9-e}(AX)^{e+1}\\
&+e\,s^{2n+2}(1-s^2)A^{11-e}(AX)^{e-1}.
\end{aligned}
\]
In particular, the coefficient of \(s^{2n}\) in the above function is
\[
 (2n+1)A^{10-e}(AX)^e+(10-e)A^{9-e}(AX)^{e+1}.
\]
At each degree \(s^{2n}\), all contributions from lower degrees have already been determined.
The equation for \(A^{10}\) first determines \([s^{2n}]f_0(s^2)\).
The equation for \(A^9(AX)\) then determines \([s^{2n}]f_1(s^2)\), and the remaining equations are solved in increasing order of \(e\).
At each step, the new coefficient has multiplier \(2n+1\), which is invertible in \(\mathbb Z_{(2)}\). This constructs all the \(f_e\) with odd denominators.

Dividing \eqref{F-expansion-at-two} by \(A^{10}\), the coefficient of \(X^e\) in this representation is \(u f_e(s^2)\). To estimate its coefficients in \(t\), note that the bound
\begin{equation}\label{t-coefficient-valuation}
 v_2([t^d]g)\ge 3d/2\qquad(d\ge0)
\end{equation}
for \(g\in\mathbb Q[[t]]\) is preserved under sums and products, since the degrees of the factors in any product contributing to \([t^d]\) sum to \(d\). It is also preserved under
\(g\mapsto(1+g)^{-1}\) for \(g(0)=0\), by geometric series.
The bound \eqref{t-coefficient-valuation} holds for \(4t\) and \(8t^2\),
so \eqref{pull} gives it for \(s\) and \(w\).
Since both \(s\) and \(w\) vanish at \(t=0\), each coefficient of \(u f_e(s^2)\) is a finite sum of contributions from the powers \(us^{2n}\) multiplied by elements of \(\mathbb Z_{(2)}\). Hence \(u f_e(s^2)\) satisfies the same bound. Taking the sum and difference of the resulting expansions of \(4(G_1+G_3)/A^{10}\) and \(4(G_1-G_3)/A^{10}\) yields \eqref{G-expansion-at-two}. 
\end{proof}

\begin{proof}[Proof of Lemma~\ref{bounds}]
\emph{A lower bound for \(v_2(T_H)\).}
Set \(M=350H\).
By \eqref{G-expansion-at-two}, we have
\[
 t^aV_\eta\equiv\sum_{m=a}^{k_{M-1}}\ \sum_{e=b}^{b+10j}c_{m,e}t^mX^e
     \pmod{q^{k_{M-1}+1}},\qquad
 v_2(c_{m,e})\ge\frac32(m-a)-3j.
\]
Here, the \(j\) factors \(G_r/A^{10}\) account for the denominator \(2^{3j}\), and
terms with \(m>k_{M-1}\) do not contribute, since \(t^mX^e\in q^m\mathbb Z[[q]]\).

Expand the determinant by multilinearity.
Every nonzero term uses \(M\) distinct pairs \((m,e)\), since repeated pairs give equal columns.
The corresponding coefficient matrix of the \(t^mX^e\) has integer entries.
As \(e\leq b+10j<50\), at most fifty selected pairs share any fixed value of \(m\). Consequently, the sum of the \(m\)-values over all selected pairs is at least \(50(0+1+\cdots+(7H-1))\).
For each \(a\), there are \(350\) columns, and the sum of all \(j\)'s is \(700H\).
Adding the coefficient bounds term by term yields
\begin{equation}\label{two}
 v_2(T_H)\ge
 \tfrac32\left(50\binom{7H}{2}-350\binom H2\right)-3\cdot700H
 =1575H^2-2100H .
\end{equation}

\emph{An upper bound for \(\lvert T_H\rvert\).}
We use powers of \(\Delta(q^2)\) to obtain decay at the cusp.
By Jacobi's product and quartic identities \cite[(20.4.3)--(20.4.5), (20.7.1)]{DLMF}
and \(\theta_3/\theta_4=1+4t\), we have
\[
 256\Delta(q^2)
 =(\theta_2\theta_3\theta_4)^8
 =\theta_3^8\theta_4^{16}\bigl(1-(1+4t)^4\bigr)^2.
\]
For \(0\le a<H\), put
\[
 m=1+\min\left\{\left\lfloor\frac{a}{8}\right\rfloor,
                \left\lfloor\frac{H-1-a}{16}\right\rfloor\right\},\qquad
 r_3=a-8(m-1),\qquad r_4=H-1-a-16(m-1).
\]
Then the new column function satisfies
\[
 \frac{(256\Delta(q^2))^m\theta_3^{r_3}\theta_4^{r_4}V_\eta}{256q^2}
 =
 \frac{\theta_4^{H-1}\Delta(q^2)}{q^2}\,
 (1+4t)^a\bigl(1-(1+4t)^4\bigr)^{2(m-1)}V_\eta.
\]
The factor \(\theta_4^{H-1}\Delta(q^2)/q^2=1+O(q)\) contributes to each row of degree \(k_i\) only a combination of rows of lower degree. Since these lie in the span of the previously retained rows, this factor acts as left multiplication by a lower triangular matrix with diagonal entries equal to one.

Group the columns according to \(\eta\), ordering them by increasing \(a\) within each group. Since \(16(m-1)\le H-1-a\), the polynomial \(x^a(1-x^4)^{2(m-1)}\) has degree at most \(H-1\). The polynomial factors on the right then act by right multiplication by a block diagonal matrix, whose block corresponding to each \(\eta\) is
\[
 \operatorname{diag}(1,4,\ldots,4^{H-1})
 \left(\binom{a''}{a'}\right)_{a',\, a''}
 \left([x^{a''}]\,x^a(1-x^4)^{2(m-1)}\right)_{a'',\, a},
 \qquad 0\le a',\,a'',\,a<H.
\]
The binomial matrix is upper triangular with diagonal entries one, while
the last matrix is lower triangular with diagonal entries one.
Thus, the determinant of each block is
\[
 \left(\prod_{a=0}^{H-1}4^a\right)\cdot 1\cdot 1
 =4^{\binom H2}.
\]
There are \(350\) blocks. Extracting the coefficients of degree \(k_i\) from the column identity, together with its factor \(1/(256q^2)\), yields 
\begin{equation}\label{eq:det}
 256^M4^{350\binom H2}|T_H|
 =
 \left|\det\left(
 [q^{k_i+2}]\bigl((256\Delta(q^2))^m
              \theta_3^{r_3}\theta_4^{r_4}V_\eta\bigr)
 \right)_{i,(a,\eta)}\right|.
\end{equation}
By construction,
\[
 m\ge1,\qquad r_3,\, r_4\ge0,\qquad
 24m+r_3+r_4=H+23,\qquad r_3<8\ \text{or}\ r_4<16.
\]
For fixed \(m\), the sum \(r_3+r_4\) is fixed, so there are at most
\(8+16=24\) pairs \((r_3,r_4)\). Each pair determines
\(a=r_3+8(m-1)\). Thus, at most \(24\cdot350=8400\) columns have the
same exponent \(m\).

Recall that \(q=e^{2\pi\mathrm{i}z}\), and put \(y=\operatorname{Im}z\).
Choose \(z_0\) in the standard fundamental domain equivalent to \(2z\)
under \(\mathrm{SL}_2(\mathbb Z)\), and put \(y_0=\operatorname{Im}z_0\).
Then \(y_0\ge\sqrt3/2\) and \(e^{-\pi y_0}<1/10\). 

The theta transformation formulas
\cite[\S20.7(viii)]{DLMF} permute
\(|\theta_j|\) for \(2\leq j\leq 4\) up to a common weight-\(1/2\) factor. 
The triangle inequality for the theta series and the quartic identity give
\[
\begin{aligned}
\left(\frac{2y}{y_0}\right)^{1/4}\max_{2\le j\le4}|\theta_j(q)|
&=\max_{2\le j\le4}|\theta_j(e^{\pi\mathrm{i}z_0})|\\
&\le \theta_3(e^{-\pi y_0})
      =1+2\sum_{j\ge1}e^{-\pi y_0 j^2}\\
&\le 1+2\sum_{j\ge1}10^{-j}
      =\frac{11}{9}<\left(\frac83\right)^{1/4}.
\end{aligned}
\]
The weight-\(12\) transformation law for \(\Delta\) and the
product formula \eqref{delta-product} yield
\[
 \begin{aligned}
 256e^{2\pi y_0}\left(\frac{2y}{y_0}\right)^6|\Delta(q^2)|
 &=256\prod_{j\ge1}|1-e^{2\pi\mathrm{i}jz_0}|^{24}\\
 &\le 256\exp\!\left(24\sum_{j\ge1}e^{-2\pi j y_0}\right)
  \le 256e^{24/99}<\left(\frac83\right)^6 .
 \end{aligned}
\]
Let \(n=k_i+2\). Since \(6m+(r_3+r_4)/4=(H+23)/4\), the preceding
bounds, after multiplication by the factor \(e^{2\pi n y}\),
give
\[
e^{2\pi n y}
 \left|(256\Delta(q^2))^m\theta_3^{r_3}\theta_4^{r_4}\right| \le
 \left(\frac43\right)^{(H+23)/4}
 \frac{e^{2\pi n y}}{y^{(H+23)/4}}\,
 y_0^{(H+23)/4}e^{-2\pi m y_0}.
\]
The last factor has its maximum over \(y_0>0\) at
\(y_0=(H+23)/(8\pi m)\).
The logarithmic derivative of the \(y\)-factor is
\[
 \frac{d}{dy}\left(2\pi n y-\frac{H+23}{4}\log y\right)
 =2\pi n-\frac{H+23}{4y}.
\]
Hence, the \(y\)-factor is minimized at \(y=(H+23)/(8\pi n)\).
By Lemma~\ref{minor}, \(n\le350H+C+1\), so the chosen circles
\(|q|=e^{-2\pi y}\) lie in a fixed compact subdisk of \(|q|<1\).
The finitely many holomorphic functions \(V_\eta\) are uniformly
bounded there. Cauchy's formula at this radius gives
\[
\left|[q^n]\bigl((256\Delta(q^2))^m
                 \theta_3^{r_3}\theta_4^{r_4}V_\eta\bigr)\right|\ll
 \left(\frac43\cdot\frac{8\pi e n}{H+23}
               \cdot\frac{H+23}{8\pi e m}\right)^{(H+23)/4}
 =\left(\frac{4n}{3m}\right)^{(H+23)/4}.
\]
Order the column exponents as \(m_0\le\cdots\le m_{M-1}\).
Since at most \(8400\) columns have any given exponent,
\(i+1\le8400m_i\). Together with \(k_i\le i+C\), this gives
\[
 \prod_{i=0}^{M-1}\frac{k_i+2}{m_i}
 \le 8400^M\prod_{i=0}^{M-1}\frac{i+C+2}{i+1}
 =8400^M\binom{M+C+1}{C+1}.
\]
Every determinant term uses each row and each column once, so the
product of the ratios \(n/m\) is the same for every permutation.
By the coefficient bound and the determinant expansion \eqref{eq:det},
\[
 \begin{aligned}
 \log\!\left(256^M4^{350\binom H2}|T_H|\right)
 &\le \log(M!)+O(M)+\frac{H+23}{4}
     \left(M\log\frac43+\sum_{i=0}^{M-1}\log\frac{k_i+2}{m_i}\right)\\
 &\le \frac{M(H+23)}4\log 11200+O(H\log H).
 \end{aligned}
\]
Here, \(\log(M!)=O(H\log H)\) and the logarithm of the binomial factor
is \(O(\log H)\), since \(C\) is fixed.
Dividing by \(350H^2\) yields
\begin{equation}\label{complex-bound}
 \limsup_{H\to\infty}\frac{\log|T_H|}{350H^2}
 \le -\frac12\log4+\frac14\log 11200=\frac14\log 700.
\end{equation}
Combining \eqref{two} and \eqref{complex-bound} gives
\[
 \liminf_{H\to\infty}
 \frac{v_2(T_H)\log2-\log|T_H|}{350H^2}
 \ge \frac92\log2-\frac14\log 700
 >\frac75.
\]
This completes the proof.
\end{proof}

\begin{remark}
The constants in \eqref{two} and \eqref{complex-bound} give a lower bound slightly above \(1/500\) for the lower relative natural density.
More elaborate column functions and finer local and complex estimates can improve this bound. Proving that the ordinary primes have relative
natural density one, or that there are infinitely many nonordinary primes, appears to require new ideas.
\end{remark}

\section*{AI Use Disclosure}
Our starting point was an observation by Calegari, Dimitrov, and Tang \cite[\S15.5]{CDT24}, who linked the infinitude of ordinary primes for Ramanujan's discriminant to the denominators of the Eichler integral with coefficients \(\tau(n)/n^{11}\). This led us to the reduction in Proposition~\ref{den}, where we recover the ordinary primes from the common denominators of \(\tau(n)/n\). 

We used OpenAI Codex interactively to develop and refine parts of the proofs of Lemmas~\ref{minor} and \ref{bounds}. We independently verified the final arguments and take full responsibility for the paper.

\end{document}